\documentclass[11pt,a4paper]{article}
\usepackage[margin=27mm,top=26mm,bottom=28mm]{geometry}
\usepackage[T1]{fontenc}
\usepackage{mathpazo,amsmath,amssymb,amsthm,booktabs,tikz}
\usepackage{microtype}
\usepackage[colorlinks=true,linkcolor=blue!35!black,citecolor=blue!35!black,urlcolor=blue!35!black]{hyperref}

\definecolor{accent}{HTML}{006258}
\definecolor{slate}{HTML}{263951}
\definecolor{soft}{HTML}{F4F7F6}
\newtheorem{theorem}{Theorem}
\newtheorem{lemma}[theorem]{Lemma}

\newtheorem{proposition}[theorem]{Proposition}
\theoremstyle{definition}

\newtheorem*{conjecture}{Conjecture}
\newcommand{\licence}{\href{https://creativecommons.org/licenses/by/4.0/}{CC BY 4.0}}
\newcommand{\doi}[1]{\href{https://doi.org/#1}{doi:\nolinkurl{#1}}}
\newcommand{\authorname}{David Kofoed Wind}
\author{\authorname}
\date{14 December 2026}
\tikzset{box/.style={draw=slate,fill=soft,rounded corners=2pt,line width=.6pt},
 pin/.style={circle,fill=slate,inner sep=1.6pt},wire/.style={draw=accent,line width=1.1pt},
 tag/.style={font=\small,inner sep=2pt}}
\title{Counterexamples to Thomassen's conjecture on\\ Hamiltonian edge deletion and contraction}
\hypersetup{pdftitle={Counterexamples to Thomassen's conjecture on Hamiltonian edge deletion and contraction},pdfauthor={David Kofoed Wind}}
\newcommand{\join}{\mathbin{\circ}}
\newcommand{\good}{\ensuremath{(\ast)}}
\newcommand{\rev}[1]{\overleftarrow{#1}}
\newcommand{\blockdiag}[3]{%
\begin{scope}[xshift=#1 cm]
\draw[box] (0,0) rectangle (2.55,1.43);
\node at (1.275,.715) {$#2$};
\foreach \h/\l/\r in {1.15/s/t,.28/x/y}{
\node[pin]at(0,\h){};\node[pin]at(2.55,\h){};
\node[tag,right]at(.07,\h){$\l_{#3}$};\node[tag,left]at(2.48,\h){$\r_{#3}$};}
\end{scope}}
\begin{document}
\maketitle
\begin{abstract}
Thomassen conjectured that every Hamiltonian graph of minimum degree at least three has an edge whose deletion and contraction both preserve Hamiltonicity. We disprove the conjecture. For each integer $n\geq 98$ we construct a 3-connected triangle-free graph on $n$ vertices with a unique Hamilton cycle and no cycle of length $n-1$. All degrees are three or four, and at most ten vertices have degree four. The longest cycle distinct from the Hamilton cycle has length $n-2$. We also obtain examples of girth five for every $n\geq 488$. The proof reduces the cycle conditions to path counts in two graphs, each obtained from a path by adding seven edges.
\end{abstract}

\section{Introduction}

For an edge $e$ of a finite simple undirected graph $G$, write $G-e$ for the graph obtained by deleting $e$, and $G/e$ for the graph obtained by contracting it and suppressing loops and parallel edges. A graph is \emph{uniquely Hamiltonian} if it has exactly one Hamilton cycle, counted as an undirected edge set.

\begin{conjecture}[Thomassen \cite{T}]
Every Hamiltonian graph $G$ of minimum degree at least three has an edge $e$ such that $G-e$ and $G/e$ are both Hamiltonian.
\end{conjecture}

Goedgebeur, Meersman and Zamfirescu \cite[Section 3.1.3]{GMZ} connected this conjecture with a question of Royle. Can a uniquely Hamiltonian graph of minimum degree at least three have no cycle missing just one vertex? Their search excluded such graphs through order 18, and through order 23 for girth at least five \cite[Observation 3.8]{GMZ}. We give an affirmative answer to Royle's question.

\begin{theorem}\label{main}
For every $n\geq 98$ there is a 3-connected triangle-free graph $G$ of order $n$ with exactly one Hamilton cycle, no $(n-1)$-cycle and at least one $(n-2)$-cycle. All vertices have degree three except for at most ten of degree four.
\end{theorem}

\begin{theorem}\label{girth}
For $98\leq n\leq102$ and for every $n\geq488$, there is a 3-connected graph of girth five and order $n$ with the same cycle properties and all degrees in $\{3,4\}$.
\end{theorem}

These are existence bounds. In particular, we do not claim that 98 is the smallest possible order. The examples also bear on a conjecture of Gir\~ao, Kittipassorn and Narayanan \cite[Conjecture 4.1]{GKN}. Given a Hamilton cycle in a graph of order $n$ and minimum degree at least three, they ask for another cycle of length at least $n-K$ for some absolute constant $K$. Our graphs show that $K$ must be at least two even under the additional restrictions in Theorem~\ref{main}. They leave the case $K=2$ open.

\begin{proposition}[{\cite[Section 3.1.3]{GMZ}}]\label{equivalence}
A Hamiltonian graph of minimum degree at least three is a counterexample to Thomassen's conjecture if and only if it is uniquely Hamiltonian and has no cycle of length one less than its order.
\end{proposition}
\begin{proof}
If there are two Hamilton cycles, take an edge on just one of them. Its deletion preserves the other cycle, and contracting it shortens the first to a Hamilton cycle of the contraction. If a cycle misses only $v$, take an edge incident with $v$ outside a given Hamilton cycle $C$. Such an edge exists by the degree bound. Its deletion preserves $C$, and contracting it makes the shorter cycle spanning.

Conversely, suppose $C$ is unique and no cycle misses exactly one vertex. An edge of $C$ cannot be deleted. For a chord $uv$ of $C$, suppose that $G/uv$ has a Hamilton cycle. Lift its two edges at the contracted vertex to edges of $G$. If they use different ends of $uv$, inserting $uv$ gives a second Hamilton cycle of $G$. If they use the same end, the lifted cycle misses just the other end. Both alternatives are impossible.
\end{proof}

\section{Reducing cycles to paths}\label{reduction}

A \emph{block} in this paper is a graph with four distinct labelled terminals $s,t,x,y$. Its left terminals are $s,x$ and its right terminals are $t,y$. We write $st$ for the endpoint pair of a path. A \emph{pair} consists of two vertex-disjoint paths whose four endpoints are the terminals. Its pairing is denoted, for example, by $sx\mid ty$. A \emph{through pair} has one end of each path on each side, so its pairing is $st\mid xy$ or $sy\mid tx$. A path or pair is \emph{full} if it covers the block and \emph{near} if it misses exactly one vertex. We use the condition
\[
  (\ast)\qquad\text{There is a unique full $st$ path and no near $st$ path.}
\]

\begin{lemma}\label{closing}
Let $B_1,B_2$ be disjoint blocks, each satisfying \good{} and the following conditions.
\begin{enumerate}
\item The only possible endpoint pairs of full paths between terminals are $st$ and $xt$.
\item There is no near $sx$ path and no full pair.
\end{enumerate}
Add the four edges $s_1t_2,t_1s_2,x_1x_2,y_1y_2$. The resulting graph is uniquely Hamiltonian and has no cycle missing exactly one vertex.
\end{lemma}

\begin{figure}[ht]
\centering
\begin{tikzpicture}
\foreach \o/\i in {0/1,7/2}{
 \begin{scope}[xshift=\o cm]
 \draw[box] (0,0) rectangle (2.7,1.79);
 \node at (1.35,.895) {$B_{\i}$};
 \end{scope}}
\foreach \h/\a/\b in {1.54/s/t,1.11/t/s,.68/x/x,.25/y/y}{
 \ifdim\h pt>1pt \draw[wire] (2.7,\h)--(7,\h);
 \else\draw[slate,line width=.85pt,dashed] (2.7,\h)--(7,\h);\fi
 \node[pin] at (2.7,\h){}; \node[pin] at (7,\h){};
 \node[tag,left] at (2.62,\h){$\a_1$};\node[tag,right] at (7.08,\h){$\b_2$};}
\end{tikzpicture}
\caption{The four joining edges in Lemma~\ref{closing}. Only the solid edges lie on the Hamilton cycle. The two blocks may have different orders.}
\end{figure}
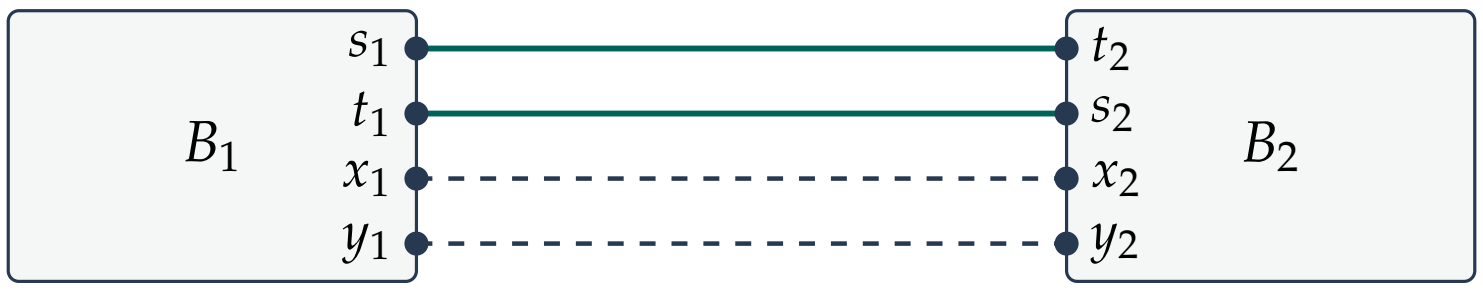

\begin{proof}
The two full $st$ paths and the first two added edges form a Hamilton cycle. Any cycle missing at most one vertex meets both blocks and crosses the cut twice or four times. Four crossings give a pair in each block. One would be full.

With two crossings there is a single path in each block, and at least one is full. If a full path has ends $x,t$, the joining edges force an $sx$ path in the other block, which can be neither full nor near. Hence a full path has ends $s,t$, forcing the same endpoints in the other block. Condition \good{} now forces the original cycle.
\end{proof}

\section{Two small graphs}\label{small}

\begin{figure}[!ht]
\centering
\begin{tabular}{@{}ccccccc@{}}
\toprule
$a$ & $b$ & $c$ & $d$ & $e$ & $f$ & $g$\\
$(0,4)$ & $(1,r-1)$ & $(2,7)$ & $(2,11)$ & $(5,13)$ & $(6,10)$ & $(8,12)$\\
\bottomrule
\end{tabular}\par\smallskip
\begin{tikzpicture}[x=.94cm,y=.78cm]
\draw[slate,thick] (0,0)--(14,0);
\foreach \a/\b/\h/\j in {0/4/1.35/a,1/14/-2.15/b,2/7/-1.04/c,2/11/2.5/d,5/13/-1.13/e,6/10/1.44/f,8/12/-.64/g}{
 \draw[accent,line width=.85pt] (\a,0) .. controls (\a,\h) and (\b,\h) .. (\b,0)
 node[pos=.5,fill=white,inner sep=.65pt,font=\small] {$\j$};}
\foreach \i in {0,...,14}{\node[circle,fill=white,draw=slate,inner sep=1.3pt,font=\scriptsize,minimum size=13pt] at (\i,0){\i};}
\foreach \i/\v in {0/t,3/x,9/y,14/s}{\node[circle,fill=slate,text=white,inner sep=1pt,font=\scriptsize,minimum size=13pt] at (\i,0){\i};\node[above,fill=white,inner sep=1pt] at (\i,.31){$\v$};}
\end{tikzpicture}
\caption{Chords of $P_r$ and a drawing of $P_{15}$. The dark vertices are the terminals.}\label{atom}
\end{figure}
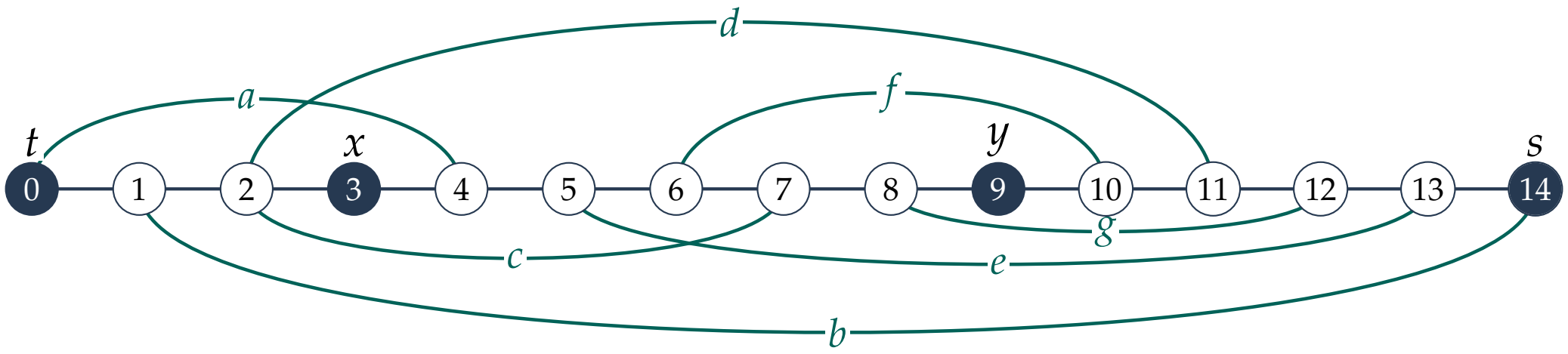

For $r\in\{14,15\}$ form $P_r$ by adding the seven chords of Figure~\ref{atom} to the path $0,1,\ldots,r-1$.
Take $(s,t,x,y)=(r-1,0,3,9)$ as terminals.

\begin{lemma}\label{seed}
Both $P_{14}$ and $P_{15}$ satisfy \good{}, have no full $sy$ path and have no full through pair. In addition $P_{15}$ has no full $xy$ path.
\end{lemma}
\begin{proof}
Table~\ref{patterns} gives a finite verification. To reproduce it, fix the prescribed endpoints and, for the near case, one omitted vertex $w\in\{1,\ldots,r-2\}$. Prescribe degrees $d_i$ equal to one at the endpoints, zero at $w$ if present, and two elsewhere. For each of the $2^7$ chord sets, let $k_i$ count its edges incident with $i$. There is at most one completion by path edges. Indeed, writing $b_i$ for the indicator of the edge from $i$ to $i+1$ gives
\[
      b_{-1}=0,\qquad b_i=d_i-k_i-b_{i-1}\quad(0\leq i<r).
\]
Retain a set only when all $b_i$ are in $\{0,1\}$ and $b_{r-1}=0$. The last value represents the absent edge beyond the path. Trace the paths from the prescribed endpoints. Any remaining non-omitted vertices form disjoint cycles.

\begin{table}[!ht]
\centering\small
\renewcommand{\arraystretch}{1.05}
\begin{tabular}{@{}clll@{}}
\toprule
$r$ & Requirement & Paths only & Contains a cycle\\
\midrule
14 & $st$ & $\varnothing$ & $bcg$\\
 & near $st$ & --- & $aceg_1,abcg_3,bdfg_7,bcfg_9,efg_9,bd_{12}$\\
 & $sy$ & --- & $aeg$\\
 & four ends & $cf,abg,dg,cefg,defg$ & $bcdfg$\\
\midrule
15 & $st$ & $\varnothing$ & $abe,bdef$\\
 & near $st$ & --- & $aceg_1,abdef_3,bce_6,efg_9,bdefg_9,bcefg_{11},bcg_{13}$\\
 & $sy$ & --- & $abcef,aeg,abdeg$\\
 & $xy$ & --- & $abcf,abdg,abcefg,abdefg,abcdefg$\\
 & four ends & $cf,abef,dg,cefg,defg$ & $abcef,abdeg,bcdefg$\\
\bottomrule
\end{tabular}
\caption{Chord sets satisfying the degree equations. Subscripts mark omitted vertices. A dash means no solution, while $\varnothing$ denotes a solution using no chords.}\label{patterns}
\end{table}

For example, in the $st$ test on $P_{15}$ the choice $abe$ leaves the path $0,4,3,2,1,14$ and a separate cycle on $5,\ldots,13$. Only the empty set gives a full $st$ path, in either graph. In the four-end test all five acyclic choices in each graph pair $s$ with $x$ and $t$ with $y$.
\end{proof}

\clearpage
\section{Operations on blocks}\label{operations}

We use two operations to control the ways a cycle can traverse a block. One changes the right terminals and converts a path with both ends on the left into a test for a through pair. The other combines the path restrictions of two blocks across a cut of size two.

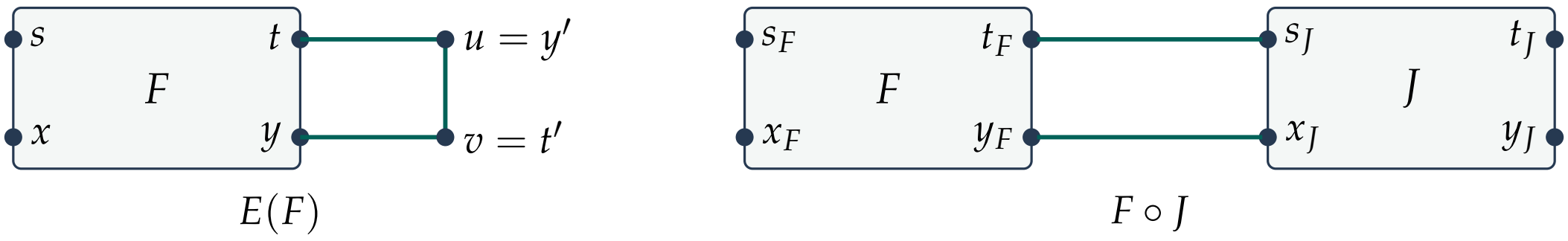
\begin{figure}[ht]
\centering
\begin{tikzpicture}
\blockdiag{0}{F}{}
\draw[wire](2.55,1.15)--(3.84,1.15)--(3.84,.28)--(2.55,.28);
\node[pin]at(3.84,1.15){};\node[pin]at(3.84,.28){};
\node[tag,right]at(3.92,1.15){$u=y'$};\node[tag,right]at(3.92,.28){$v=t'$};
\blockdiag{6.5}{F}{F}
\blockdiag{11.15}{J}{J}
\foreach \h in {1.15,.28}{\draw[wire,shorten <=1.4pt,shorten >=1.4pt](9.05,\h)--(11.15,\h);}
\node[tag] at (2.37,-.40){$E(F)$};
\node[tag] at (10.1,-.40){$F\join J$};
\end{tikzpicture}
\caption{The extension introduces two terminals. The join makes four terminals internal.}\label{operationsfig}
\end{figure}

The \emph{extension} $E(F)$ adds the path $t,u,v,y$ with two new vertices $u,v$ and takes the new terminal list to be $(s,v,x,u)$. The \emph{join} $F\join J$ of disjoint blocks adds the two edges $t_Fs_J,y_Fx_J$ and retains the outer terminals $(s_F,t_J,x_F,y_J)$. Figure~\ref{operationsfig} illustrates both operations.

\begin{lemma}\label{ext}
Suppose $F$ satisfies \good{} and has no full $sy$ path. Then $E(F)$ satisfies \good{}. It inherits the absence of a full path of each of the types $sy,xy,ty$ whenever that type is absent in $F$. Moreover,
\begin{enumerate}
\item a full or near $sx$ path in $E(F)$ induces a through pair of the same coverage in $F$,
\item a full or near through pair in $E(F)$ induces a through pair of the same coverage in $F$,
\item a full pair in $E(F)$ requires a full $sx$ path or a full pair in $F$.
\end{enumerate}
\end{lemma}
\begin{proof}
A full or near $sv$ path containing $u$ must end in $t,u,v$. Omitting $u$ would require a full $sy$ path in $F$. This proves \good{}, since appending $u,v$ to the unique full $st$ path works. A full path from $s$ or $x$ to $u$ must end in $y,v,u$. A full $vu$ path cannot use the edge $vu$, so deleting its endpoints leaves a full $yt$ path.

A full or near $sx$ path must contain both new vertices. Omitting either would leave the other with only one available neighbour at an internal vertex of the path. It therefore uses $t,u,v,y$ in one direction or the other. Deleting $u,v$ leaves a through pair.

In a pair, $u,v$ are endpoints. If the edge $uv$ is present it is a whole path, and the other path has ends $s,x$. Otherwise deleting $u,v$ replaces those endpoints by $t,y$ respectively, preserving the number of missed vertices. In a through pair only this second case is possible.
\end{proof}

\begin{lemma}\label{joinlemma}
Suppose $F,J$ satisfy \good{}, $F$ has no full $sy$ path and $J$ has no full $xt$ path. Then $F\join J$ satisfies \good{}. A full $sx$ path in the join requires a full through pair in $F$, and a full $ty$ path requires one in $J$. A through pair in the join restricts to a through pair on each side.
\end{lemma}
\begin{proof}
An $st$ path crosses the cut once. With the edge $t_Fs_J$, a full or near path must use the unique full $st$ path on each side, since neither side admits a near one. With $y_Fx_J$ it would miss at least one vertex on each side. A spanning path with both endpoints on the same side crosses twice and gives the asserted through pair on that side. In a through pair each path must cross once, using one joining edge.

More generally, any pair uses zero or two joining edges because each side contains two endpoints. With two crossings its restriction to each side is a pair on that block's four terminals.
\end{proof}
\section{Assembly}\label{assembly}
Write $\rev{F}$ for the reversal of a block, which exchanges $s,t$ and $x,y$ simultaneously. Write $X(F)$ for the block obtained by exchanging only $x,y$. Take a fresh copy of each factor whenever it occurs. For $p,q\in\{14,15\}$ put
\[
  D_q=E(P_q),\quad Q=D_{15},\quad
  K_{p,q}=P_p\join\rev{D_q},\quad L_{p,q}=X(K_{p,q}).
\]

\begin{lemma}\label{L}
The block $L_{p,q}$ satisfies \good{}, has no full $sy$ or $xt$ path and has no full pair.
\end{lemma}
\begin{proof}
Lemmas~\ref{seed} and~\ref{ext} show that $D_q$ satisfies \good{}, has no full $sy$ or $sx$ path and has no full through pair. For $Q$ the full $xy$ path is also excluded. Reversing $D_q$ excludes full $xt$ and $ty$ paths. Hence Lemma~\ref{joinlemma} gives \good{} for $K_{p,q}$. Neither factor has a full through pair, so $K_{p,q}$ has no full $sx$ or $ty$ path.

A full pair in $K_{p,q}$ using no joining edge would require a full $ty$ path on the right. If it used both joining edges then each factor would have a full pair of type $sx\mid ty$. The right-hand path of the first factor and the left-hand path of the second would close a cycle with the joining edges. Thus there is no full pair. Exchanging $x,y$ changes the two excluded path types to $sy,xt$ and preserves \good{}.
\end{proof}

Choose a nonempty sequence $L_1,\ldots,L_k$ of these blocks. Set $H_0=Q$ and
\[
     H_i=H_{i-1}\join L_i\quad(1\le i\le k),\qquad B=E^j(H_k)\quad(j\ge1).
\]
Here $E^j$ denotes $j$ successive extensions.

\begin{lemma}\label{B}
Every such $B$ satisfies the hypotheses of Lemma~\ref{closing}.
\end{lemma}
\begin{proof}
We first show that each $H_i$ satisfies \good{} and has no full $sx,sy,xy$ path or full through pair. This holds for $Q$ by the observations in the proof of Lemma~\ref{L}. For the inductive step, write $A=H_{i-1}$ and $J=L_i$. Lemma~\ref{joinlemma} gives \good{} and excludes a full $sx$ path. A full $sy$ or $xy$ path crossing via $t_As_J$ would require a full $sy$ path in $J$. Crossing via $y_Ax_J$ would require a full $sy$ or $xy$ path in $A$. Neither can occur.

In fact for $i\ge1$ there is no full pair of any kind. With two crossings it would give a full pair in $J$, and with none it would give a full $sx$ path in $A$. A near through pair would be full on at least one side, which is impossible since neither factor admits a full through pair. Finally, a full $ty$ path would give a full through pair in $J$.

Thus $H_k$ has no full $sx,sy,xy,ty$ path, no full pair and no near through pair. Lemma~\ref{ext} preserves all these exclusions and \good{} at every extension. The first extension also excludes a near $sx$ path, as does each subsequent one. Only $st$ and possibly $xt$ remain as full terminal path types.
\end{proof}

\section{Structure and orders of the examples}
Join any two of the blocks $B$ by Lemma~\ref{closing} and call the resulting graph $G$. Denote its unique Hamilton cycle by $C$. Its order on each block is explicit. Read $P_r$ in decreasing numerical order, concatenate at a join, and append $u,v$ at an extension. A reversal reverses this order, and $X$ leaves it unchanged.

\paragraph{Degrees and cycle lengths.}
Every terminal gains precisely one edge when it becomes internal or when the blocks are joined to form $G$. Newly introduced vertices have initial degree two. In $P_{15}$ only vertex 2 ends with degree four. In $P_{14}$ the same is true of vertices 2 and 13. All other final degrees are three. The initial $P_{15}$ in $Q$ gives the first 15 vertices on one block. Numbering from zero in path order, the chords $(2,6)$ and $(4,8)$ allow the replacement
\[
       2,3,4,5,6,7,8 \quad\longmapsto\quad 2,6,5,4,8 .
\]
This gives a cycle missing precisely vertices 3 and 7. Lemma~\ref{closing} excludes any longer cycle other than $C$.

\paragraph{Connectivity.}
Call two chords \emph{crossing} when their endpoints alternate in the path or cyclic order. In each intermediate block the graph on its chords, with crossing as adjacency, is connected. Also, each of $x,y$ lies strictly between the endpoints of some chord in the path order. In $P_r$ the crossings
\[
       ab,\ ac,\ ad,\ ce,\ cf,\ dg
\]
connect the seven chords, and $a,e$ contain $x,y$ respectively in their interiors. Both properties survive relabelling and reversal. In a join the new chord $y_Fx_J$ crosses one old chord in each factor by the interior property. In an extension the new chord $yv$ crosses an old chord spanning $y$ and contains the new secondary terminal $u$ in its interior. In the final graph both $x_1x_2$ and $y_1y_2$ cross an old chord in each block. This proves connectedness of the crossing graph of $C$.

If deleting two vertices disconnected $G$, the two open arcs between them on $C$ would be nonempty and have no chord between them. Each arc contains a vertex incident with a chord because the minimum degree is three. All chords then lie in one or the other closed arc, and no chord of one group crosses a chord of the other. A chord between the two deleted vertices would itself be isolated. This contradicts connectedness of the crossing graph. Deleting one vertex leaves a spanning path, so $G$ is 3-connected.

\paragraph{Girth.}
In either $P_r$ adjacent vertices have no common neighbour and any two vertices have at most one common neighbour, by Figure~\ref{atom} and the path edges. The cycle $0,1,2,3,4,0$ has length five. An extension adds a path of length three and hence creates no triangle. It creates no 4-cycle unless the old right terminals were adjacent. This adjacency is absent in $P_r$. A cycle using both edges of a join has length at least five whenever at least one of the two terminal pairs facing the cut is nonadjacent. This holds for $K_{p,q}$ on its left factor and for every $H_i$ on its right factor, since the two left terminals of $L_i$ come from different factors of $K_{p,q}$ and are not joined. The same holds for the two right terminals of $L_i$. In particular the first extension of $H_k$ creates no 4-cycle.

The only adjacent terminals in $B$ are its final $t,y$. The four joining edges in Lemma~\ref{closing} match these two to $s,y$ in the opposite block. Thus no triangle or 4-cycle crosses the final cut. It follows that $G$ has girth five when both final exponents $j$ equal one, and girth four otherwise.

\paragraph{Choice of orders.}
The order of $B$ is
\[
       17+ \sum_{i=1}^{k}(p_i+q_i+2) + 2j .
\]
For Theorem~\ref{main} take one $L$ on each side. With $j=1$ the orders of the individual blocks can be $49,50,51$. Begin with orders $49,49$ or $49,50$ according to parity and increase the first exponent to add an arbitrary even number of vertices. There are two fixed copies of $P_{15}$ and four further small graphs, so at most $2+4\cdot2=10$ vertices have degree four.

For Theorem~\ref{girth}, keep both exponents equal to one. With $h\ge2$ copies of $L$ in total, each contributing independently 30, 31 or 32 vertices, we obtain the entire integer interval
\[
                      [38+30h,\ 38+32h] .
\]
For $h=2$ this gives 98 through 102. For $h\ge15$ consecutive intervals overlap, starting at $38+30\cdot15=488$. This proves both theorems.\hfill$\square$

\section{An explicit counterexample and reproducibility}\label{explicit}
For the graph of order 98 start with the cycle $0,1,\ldots,97,0$. Add the following 26 chords, a second copy of each with both labels increased by 49, and the two chords $(11,60)$ and $(47,96)$.
\begin{center}
\small
\begin{tabular}{@{}rrrrrrr@{}}
\toprule
$(0,13)$ & $(1,9)$ & $(2,6)$ & $(3,12)$ & $(4,8)$ & $(5,16)$ & $(7,12)$\\
$(10,14)$ & $(15,36)$ & $(17,25)$ & $(17,29)$ & $(18,22)$ & $(19,28)$ & $(20,24)$\\
$(21,32)$ & $(23,28)$ & $(26,30)$ & $(27,48)$ & $(31,42)$ & $(33,37)$ & $(34,46)$\\
$(35,40)$ & $(35,44)$ & $(38,46)$ & $(39,43)$ & $(41,45)$ &&\\
\bottomrule
\end{tabular}
\end{center}
This is the construction with $p=q=14$, $k=j=1$ on both sides. The terminals on the first side are $(0,48,11,47)$. There are 152 edges and ten vertices of degree four. Taking $p=q=15$ instead gives the 102-vertex example with 156 edges and six vertices of degree four.

The ancillary program \texttt{verify.py} reproduces Table~\ref{patterns} and constructs the examples from the block operations. As a separate check, it counts Hamilton cycles by processing vertices in order, recording the endpoints of unfinished paths and discarding premature cycles. It finds one Hamilton cycle in each of the two examples and none in any single-vertex deletion. These large-graph counts are not needed in the proof.

\paragraph{Use of AI and availability.}
OpenAI's ChatGPT was used to search for the small graphs, develop the construction and proofs, write and run the verification programs, and draft the manuscript. The ancillary files contain the code and edge lists. This work is distributed under \licence.


\begin{thebibliography}{9}
\bibitem{GKN} A. Gir\~ao, T. Kittipassorn and B. Narayanan.
Long cycles in Hamiltonian graphs. \emph{Israel J. Math.} \textbf{229} (2019), 269--285.
\doi{10.1007/s11856-018-1798-6}.
\bibitem{GMZ} J. Goedgebeur, B. Meersman and C. T. Zamfirescu.
Graphs with few Hamiltonian cycles. \emph{Math. Comp.} \textbf{89} (2020), 965--991.
\doi{10.1090/mcom/3465}. See also \href{https://arxiv.org/abs/1812.05650}{arXiv:1812.05650}.
\bibitem{T} C. Thomassen. On the number of Hamiltonian cycles in bipartite graphs.
\emph{Combin. Probab. Comput.} \textbf{5} (1996), 437--442.
\doi{10.1017/S0963548300002182}.
\end{thebibliography}
\end{document}